\documentclass[onefignum,onetabnum]{siamart171218}
\usepackage{amssymb,booktabs,graphicx,array}
\usepackage[shortlabels]{enumitem}
\numberwithin{theorem}{section}
\newsiamremark{remark}{Remark}
\newsiamremark{example}{Example}
\crefname{remark}{Remark}{Remarks}
\crefname{example}{Example}{Examples}

\makeatletter
\AtBeginDocument{%
  \def\refstepcounter@optarg[#1]#2{%
    \cref@old@refstepcounter{#2}%
    \cref@constructprefix{#2}{\cref@result}%
    \@ifundefined{cref@#1@alias}%
      {\def\@tempa{#1}}%
      {\def\@tempa{\csname cref@#1@alias\endcsname}}%
    \protected@edef\cref@currentlabel{%
      [\@tempa][\arabic{#2}][\cref@result]%
      \csname p@#2\endcsname\csname the#2\endcsname}}%
}
\makeatother

\newcommand{\one}{\mathbf 1}
\newcommand{\R}{\mathbb R}
\newcommand{\vecf}{\operatorname{vec}_f}
\newcommand{\cN}{\mathcal N}
\newcommand{\cC}{\mathcal C}
\newcommand{\tx}{\tilde x}
\newcommand{\tW}{\widetilde W}

\headers{Symmetry-preserving preconditioning for logistic regression}{T. Ahmed and Y.-J. Lee}

\title{Symmetry-Preserving Preconditioning for Newton--CG in Multiclass Logistic Regression\thanks{Submitted to SIAM Undergraduate Research Online.
\funding{Y.-J.~Lee was supported by NSF grant DMS-2208499.}}}

\author{Tasneem Ahmed\thanks{Liberal Arts and Science Academy, Austin, TX
  (\email{[student email]}).}
\and Young-Ju Lee\thanks{Faculty sponsor. Department of Mathematics, Texas State University, San Marcos, TX
  (\email{yjlee@txstate.edu}).}}

\ifpdf
\hypersetup{
  pdftitle={Symmetry-Preserving Preconditioning for Newton--CG in Multiclass Logistic Regression},
  pdfauthor={T. Ahmed and Y.-J. Lee}
}
\fi

\begin{document}
\maketitle

\begin{abstract}
Multiclass logistic regression is invariant under adding a common weight vector to every class
and a common constant to every class bias. We characterize all directions along which the
cross-entropy loss is constant, with the bias written explicitly, and prove that they form exactly
the null space of the Hessian at every point. These directions define a centered subspace on which
the Newton equations can be solved. We show that conjugate gradients preserve this subspace for
ridge-regularized Newton systems with centered right-hand sides and initial guesses, and that a
symmetric positive definite preconditioner preserves centering in every centered PCG solve exactly
when it maps common-shift directions into themselves. This criterion distinguishes ordinary Jacobi
scaling, which breaks centering, from feature-block constructions, which preserve it and reproduce
the Hessian on the null space. In MATLAB experiments on MNIST at $\lambda=10^{-5}$, feature-block
preconditioning reduced wall-clock time by 31.6\% at 30,000 training examples and by 24.3\% at 60,000.
In follow-up runs at 30,000 examples, it was 13.1 times as fast as unpreconditioned Newton--CG at
$\lambda=10^{-8}$ and 42.0 times as fast at $\lambda=10^{-10}$. The advantage was concentrated at
larger training sizes, and the full feature block recorded no inner-solve failures in these runs.
\end{abstract}

\begin{keywords}
multiclass logistic regression, softmax, Newton--CG, preconditioned conjugate gradients, null space, block Jacobi
\end{keywords}

\begin{AMS}
65F08, 65K10, 90C25, 62J12
\end{AMS}

\section{Introduction}
Newton methods for multiclass logistic regression obtain a search direction by solving a Hessian
system at each outer iteration. Inexact Newton methods permit approximate solutions of these
systems~\cite{DES}, and conjugate gradients (CG)~\cite{HS} provide an inner iteration for symmetric
positive definite systems; see~\cite{LWK,HCL} for truncated Newton methods for logistic regression.
The softmax parameterization creates a redundancy: adding the same linear score to every class, or
the same constant to every class bias, leaves the predicted probabilities unchanged. The Hessian is
therefore singular, as is well known~\cite{KNR}, and a ridge term makes it positive definite while
leaving the common-shift directions as eigenvectors with the small eigenvalue $\lambda$.

This paper makes four contributions.
\begin{enumerate}[label=(\arabic*)]
\item We write the model, gradient and Hessian with the bias explicitly, and characterize all
directions along which the loss is constant (Lemma~\ref{lem:Z} and Corollary~\ref{cor:bias}).
\item We prove that these directions are exactly the null space of the Hessian, at every point
(Theorem~\ref{thm:null}).
\item We characterize when CG and preconditioned CG (PCG) preserve the centered subspace orthogonal
to the common shifts (Theorem~\ref{thm:cg} and Theorem~\ref{thm:pcg}).
\item We use this criterion to analyze four preconditioners and compare them on MNIST~\cite{LeCun}.
The feature-block preconditioner preserves centering and agrees with the Hessian on the null space
(Proposition~\ref{prop:fb-null}); robustness with respect to the ridge parameter is analyzed in the companion
work~\cite{AL-FM}.
\end{enumerate}

\section{Softmax symmetry and Hessian structure}\label{sec:model}

\paragraph{Model with bias.}
Let $d$ denote the number of original features (pixel coordinates for image data).
For $i=1,\dots,N$, let $x_i\in\R^d$ be a feature vector and $y_i\in\R^K$ its one-hot class
label: if sample $i$ belongs to class $t_i\in\{1,\dots,K\}$, then $y_i=e_{t_i}$. The
model has class weights $W\in\R^{d\times K}$ and a bias $b\in\R^K$. The scores and probabilities are
\[
 s_i=W^\top x_i+b,\qquad
 (p_i)_k=\frac{\exp((s_i)_k)}{\sum_{\ell=1}^K\exp((s_i)_\ell)} .
\]
\paragraph{Absorbing the bias.} Let $\tilde d=d+1$ denote the number of features including
the constant bias feature. Put
\[
 \tx_i=\begin{pmatrix}x_i\\1\end{pmatrix}\in\R^{\tilde d},\qquad
 \tW=\begin{pmatrix}W\\ b^\top\end{pmatrix}\in\R^{\tilde d\times K}.
\]
Then $s_i=\tW^\top\tx_i$. In formulas that absorb the bias, we abbreviate $\tW$ and $\tx_i$
as $W$ and $x_i$, respectively. The last coordinate $\tilde d$ indexes the \emph{bias row}.
For the model without an intercept, omit this row and use the original feature dimension $d$.

\paragraph{Objective.} The summed cross-entropy and its ridge-regularized form are
\[
 F_0(W)=-\sum_{i=1}^Ny_i^\top\log p_i,\qquad F_\lambda(W)=F_0(W)+\frac\lambda2\|W\|_F^2,\quad\lambda>0 .
\]
The logarithm acts entrywise, and $y_i^\top\log p_i=\log(p_i)_{t_i}$ is the log-probability of the true class. The ridge term includes the bias row; Remark~\ref{rem:unreg-bias} treats
an unregularized bias.

\paragraph{All quantities with the bias written out.} For comparison, we record
every quantity in the original variables $(W,b)$ with $W\in\R^{d\times K}$, $b\in\R^K$ and
$x_i\in\R^d$. These formulas correspond to the absorbed notation above.
\begin{itemize}
\item Loss: $F_0(W,b)=-\sum_iy_i^\top\log p_i$ with $p_i=\sigma(W^\top x_i+b)$, and
$F_\lambda(W,b)=F_0(W,b)+\frac\lambda2\bigl(\|W\|_F^2+\|b\|^2\bigr)$.
\item Gradient:
\[
 \nabla_WF_0=\sum_ix_i(p_i-y_i)^\top\in\R^{d\times K},\qquad \nabla_bF_0=\sum_i(p_i-y_i)\in\R^K .
\]
\item Hessian, in the ordering (rows of $W$, then $b$):
\[
 H_0=\begin{pmatrix}\sum_i(x_ix_i^\top)\otimes C_i & \sum_ix_i\otimes C_i\\[2pt] \sum_ix_i^\top\otimes C_i & \sum_iC_i\end{pmatrix},
 \qquad H_\lambda=H_0+\lambda I_{\tilde d K} .
\]
The upper-left block is the weight--weight part, the lower-right block $\sum_iC_i$ is the
bias--bias part, and the off-diagonal blocks couple weights and bias. With $\tx_i=(x_i;1)$, the whole
matrix is $\sum_i(\tx_i\tx_i^\top)\otimes C_i$.
\item Common shifts: $(W,b)\mapsto(W+v\one_K^\top,\ b+c\one_K)$, $v\in\R^d$, $c\in\R$, changes every score of
sample $i$ by $v^\top x_i+c$ and leaves every $p_i$ unchanged.
\item Centering: $W\one_K=0$ and $b^\top\one_K=0$.
\item Feature blocks: $B_j=\sum_ix_{ij}^2C_i+\lambda I_K$ for pixel $j$, and $B_{\rm bias}=\sum_iC_i+\lambda I_K$.
\end{itemize}

\paragraph{Symmetry.} Adding $v\one_K^\top$ to $W$, $v\in\R^{\tilde d}$, adds $v^\top x_i$ to every component of
$s_i$, leaving $p_i$ unchanged. For the bias row this is the shift $b\mapsto b+c\one_K$, which adds
$c$ to every score. Let $\vecf(W)$ stack the rows of $W$, each as a $K$-vector, in feature-major
order. The common-shift and centered subspaces are
\[
 \cN=\{v\otimes\one_K:\ v\in\R^{\tilde d}\},\qquad \cC=\cN^\perp .
\]
Since $\vecf(W)^\top(v\otimes\one_K)=v^\top W\one_K$, we have $\vecf(W)\in\cC$ exactly when $W\one_K=0$;
for the bias row this means $b^\top\one_K=0$. Differentiating the loss gives
\begin{equation}\label{eq:gradhess}
 G_0=\sum_{i=1}^Nx_i(p_i-y_i)^\top,\qquad H_0=\sum_{i=1}^N(x_ix_i^\top)\otimes C_i,\qquad
 C_i=\operatorname{diag}(p_i)-p_ip_i^\top .
\end{equation}
The last row of $G_0$ is the bias gradient $\sum_i(p_i-y_i)^\top$. The ridge gradient is
$G_0+\lambda W$, and the ridge Hessian is $H_\lambda=H_0+\lambda I_{\tilde d K}$.

\begin{lemma}\label{lem:C}
If every component of $p_i$ is positive, then $C_i$ is positive semidefinite,
$\ker C_i=\operatorname{span}\{\one_K\}$ and $\operatorname{rank}C_i=K-1$.
\end{lemma}
\begin{proof}
Fix $z\in\R^K$, write $p_k=(p_i)_k$ and let $\mu=\sum_kp_kz_k$. Then
\[
 z^\top C_iz=\sum_kp_kz_k^2-\mu^2 .
\]
Expanding the weighted sum of squares,
\[
 \sum_kp_k(z_k-\mu)^2=\sum_kp_kz_k^2-2\mu\sum_kp_kz_k+\mu^2\sum_kp_k=\sum_kp_kz_k^2-\mu^2=z^\top C_iz .
\]
Every square and every weight is nonnegative, so $z^\top C_iz\ge0$. If $C_iz=0$, the weighted sum of
squares vanishes; since each $p_k>0$, every $z_k=\mu$, so $z=\mu\one_K$. Conversely
$C_i\one_K=p_i-p_i(p_i^\top\one_K)=0$. Hence $\ker C_i=\operatorname{span}\{\one_K\}$, and rank--nullity gives
$\operatorname{rank}C_i=K-1$.
\end{proof}

\subsection{The null space of the loss and of its Hessian}\label{sec:null}
We now identify the directions along which the loss does not change and show that they coincide
with the null space of the Hessian, at every point. Let $\mathcal U=\operatorname{span}\{x_1,\dots,x_N\}\subseteq\R^{\tilde d}$
be the data span and $\mathcal U^\perp$ its orthogonal complement, and define
\begin{align*}
 \mathcal Z&=\{S\in\R^{\tilde d\times K}:\ S^\top x_i\in\operatorname{span}\{\one_K\}\ \text{for every }i\},\\
 \mathcal K(F_0)&=\{S\in\R^{\tilde d\times K}:\ F_0(W+tS)=F_0(W)\ \text{for all }W\in\R^{\tilde d\times K},\ t\in\R\}.
\end{align*}
Here, as agreed in Section~\ref{sec:model}, $x_i$ and $W$ are the augmented feature vector and weight
matrix, so $S$ contains a bias row; Section~\ref{sec:null-bias} restates everything for the pair $(W,b)$.
$\mathcal K(F_0)$ is the \emph{constancy space} of $F_0$~\cite{Rockafellar}, the kernel of $F_0$ in the
sense of semicoercive functionals~\cite{LP}. For a direction $S$ we write $H_0(W)[S]$ for the
Hessian applied to $S$; in matrix form
\begin{equation}\label{eq:hessmat}
 H_0(W)[S]=\sum_{i=1}^Nx_i\bigl(C_iS^\top x_i\bigr)^\top ,
 \qquad
 \langle S,H_0(W)[S]\rangle=\sum_{i=1}^N(S^\top x_i)^\top C_i(S^\top x_i),
\end{equation}
where $\langle A,B\rangle=\operatorname{tr}(A^\top B)$ and $C_i=C_i(W)$. In feature-major coordinates
$H_0(W)[S]$ is $H_0\vecf(S)$ with $H_0$ from \eqref{eq:gradhess}.

\begin{lemma}[Structure of $\mathcal Z$]\label{lem:Z}
A matrix $S$ belongs to $\mathcal Z$ if and only if
\[
 S=v\one_K^\top+R,\qquad v\in\R^{\tilde d},\quad R\one_K=0,\quad R^\top x_i=0\ \text{for every }i .
\]
The decomposition is unique, with $v=\frac1KS\one_K$ and $R=SQ$. In feature-major coordinates,
\[
 \vecf(\mathcal Z)=\bigl(\R^{\tilde d}\otimes\operatorname{span}\{\one_K\}\bigr)\oplus\bigl(\mathcal U^\perp\otimes\one_K^\perp\bigr)
 =\cN\oplus\bigl(\mathcal U^\perp\otimes\one_K^\perp\bigr),
\]
and $\dim\mathcal Z=\tilde d+(\tilde d-r)(K-1)$, where $r=\dim\mathcal U$. In particular $\mathcal Z=\{v\one_K^\top\}$, i.e.\
$\vecf(\mathcal Z)=\cN$, if and only if the $x_i$ span $\R^{\tilde d}$.
\end{lemma}
\begin{proof}
A vector $z\in\R^K$ lies in $\operatorname{span}\{\one_K\}$ if and only if $Qz=0$. Hence $S\in\mathcal Z$ if and
only if $QS^\top x_i=(SQ)^\top x_i=0$ for every $i$, i.e.\ every column of $SQ$ lies in $\mathcal U^\perp$.
Write $S=S(I-Q)+SQ$. Since $I-Q=\frac1K\one_K\one_K^\top$, the first term is $v\one_K^\top$ with
$v=\frac1KS\one_K$, and it satisfies $(v\one_K^\top)^\top x_i=(v^\top x_i)\one_K$ for any $v$. The second term
$R=SQ$ satisfies $R\one_K=0$, and $S\in\mathcal Z$ holds exactly when $R^\top x_i=0$ for all $i$. Conversely,
if $S=v\one_K^\top+R$ with $R\one_K=0$, then $S\one_K=Kv$ and $SQ=R$, which proves uniqueness.

For the vector form, use $\vecf(ua^\top)=u\otimes a$. The first part gives $\vecf(v\one_K^\top)=v\otimes\one_K$.
A matrix $R$ with $R\one_K=0$ and columns in $\mathcal U^\perp$ can be written as
$R=\sum_mu_ma_m^\top$ with $u_m\in\mathcal U^\perp$ and $a_m\perp\one_K$, so
$\vecf(R)\in\mathcal U^\perp\otimes\one_K^\perp$. The two parts are orthogonal because
$\langle v\one_K^\top,R\rangle=v^\top R\one_K=0$. The dimensions are $\tilde d$ and $(\tilde d-r)(K-1)$.
\end{proof}

\begin{theorem}[Constancy space $=$ Hessian null space]\label{thm:null}
For every $W\in\R^{\tilde d\times K}$,
\[
 \mathcal K(F_0)=\operatorname{null}H_0(W)=\mathcal Z .
\]
In particular, the null space of the Hessian is the same at every point. If the $x_i$ span $\R^{\tilde d}$,
then $\mathcal K(F_0)=\operatorname{null}H_0(W)=\{v\one_K^\top:\ v\in\R^{\tilde d}\}$, i.e.\ $\ker H_0=\cN$ in feature-major
coordinates.
\end{theorem}
\begin{proof}
We prove the cycle of inclusions
$\mathcal Z\subseteq\mathcal K(F_0)\subseteq\operatorname{null}H_0(W)\subseteq\mathcal Z$ for an arbitrary fixed $W$.

\emph{Step 1: $\mathcal Z\subseteq\mathcal K(F_0)$.} Let $S\in\mathcal Z$, so $S^\top x_i=c_i\one_K$ for numbers $c_i$.
For any $W$ and $t$, the scores of sample $i$ at $W+tS$ are
\[
 (W+tS)^\top x_i=s_i+tc_i\one_K .
\]
For any $s\in\R^K$ and $a\in\R$,
\[
 \sigma(s+a\one_K)_k=\frac{e^{s_k+a}}{\sum_\ell e^{s_\ell+a}}=\frac{e^{a}e^{s_k}}{e^{a}\sum_\ell e^{s_\ell}}=\sigma(s)_k ,
\]
so $p_i(W+tS)=p_i(W)$ for every $i$. Since $F_0$ depends on $W$ only through the probabilities,
$F_0(W+tS)=F_0(W)$. Hence $S\in\mathcal K(F_0)$.

\emph{Step 2: $\mathcal K(F_0)\subseteq\operatorname{null}H_0(W)$.} Let $S\in\mathcal K(F_0)$. The function
$\varphi(t)=F_0(W+tS)$ is constant, so
\[
 0=\varphi''(0)=\langle S,H_0(W)[S]\rangle .
\]
$H_0(W)$ is symmetric positive semidefinite, being a sum of Kronecker products of positive
semidefinite matrices (or, directly, by \eqref{eq:hessmat} and Lemma~\ref{lem:C}). For a symmetric positive
semidefinite operator $A$, $\langle S,AS\rangle=0$ implies $AS=0$: write $A=A^{1/2}A^{1/2}$, then
$\|A^{1/2}S\|^2=0$, so $A^{1/2}S=0$ and $AS=0$. Hence $H_0(W)[S]=0$.

\emph{Step 3: $\operatorname{null}H_0(W)\subseteq\mathcal Z$.} Let $H_0(W)[S]=0$. Then, by \eqref{eq:hessmat},
\[
 0=\langle S,H_0(W)[S]\rangle=\sum_{i=1}^N(S^\top x_i)^\top C_i(S^\top x_i).
\]
Every term is nonnegative by Lemma~\ref{lem:C}, so every term vanishes. Since all softmax probabilities
are positive, Lemma~\ref{lem:C} gives $\{z:\ z^\top C_iz=0\}=\ker C_i=\operatorname{span}\{\one_K\}$. Hence
$S^\top x_i\in\operatorname{span}\{\one_K\}$ for every $i$, i.e.\ $S\in\mathcal Z$.

The three inclusions give equality. The set $\mathcal Z$ does not depend on $W$, so neither does
$\operatorname{null}H_0(W)$. The last statement follows from Lemma~\ref{lem:Z}.
\end{proof}

\begin{corollary}\label{cor:grad}
For every $W$ and every $S\in\mathcal Z$, we have $\langle\nabla F_0(W),S\rangle=0$ and
$H_0(W)[S]=0$. Directly, with $S^\top x_i=c_i\one_K$,
\begin{align*}
 \langle\nabla F_0(W),S\rangle&=\sum_i(p_i-y_i)^\top S^\top x_i=\sum_ic_i(p_i-y_i)^\top\one_K=0,\\
 H_0(W)[S]&=\sum_ix_i\bigl(c_iC_i\one_K\bigr)^\top=0 .
\end{align*}
\end{corollary}

\begin{remark}[Why the two spaces coincide here]\label{rem:coincide}
For a general smooth convex function the constancy space and the Hessian null space can differ.
For $f(x)=x^4$, the Hessian at $0$ vanishes although $f$ is constant along no direction; for
$f(x)=\frac12x^\top Ax-b^\top x$ with $b\notin\operatorname{range}A$, $f$ is affine but not constant along part of
$\operatorname{null}A$. Two properties of $F_0$ exclude both effects. First, the null space of each
$C_i(W)$ is $\operatorname{span}\{\one_K\}$ at every $W$, because softmax probabilities are always positive;
hence $\operatorname{null}H_0(W)$ does not depend on $W$. Second, $F_0\ge0$ is bounded below, so it cannot
be affine with nonzero slope along any direction; Step~1 shows directly that the slope is zero.
\end{remark}

\subsection{The null space with the bias written explicitly}\label{sec:null-bias}
We now undo the augmentation and state Lemma~\ref{lem:Z} and Theorem~\ref{thm:null} for the original variables. Write a
direction of the augmented weights as
\[
 S=\begin{pmatrix}S_W\\ s_b^\top\end{pmatrix},\qquad S_W\in\R^{d\times K},\quad s_b\in\R^K ,
\]
where $S\in\R^{\tilde d\times K}$. Here $x_i\in\R^d$ denotes the original feature vector.
Moving along $S$ means $W\mapsto W+tS_W$ and $b\mapsto b+ts_b$, and the scores change by
\begin{equation}\label{eq:score-bias}
 (W+tS_W)^\top x_i+(b+ts_b)=s_i+t\bigl(S_W^\top x_i+s_b\bigr).
\end{equation}

\begin{corollary}[Null space with bias]\label{cor:bias}
For every $(W,b)$, the following are equivalent for a direction $(S_W,s_b)$:
\begin{enumerate}[label=(\roman*)]
\item $F_0$ is constant along it: $F_0(W+tS_W,\,b+ts_b)=F_0(W,b)$ for all $W$, $b$ and $t$;
\item it lies in the null space of the Hessian of $F_0$ with respect to $(W,b)$ at $(W,b)$;
\item $S_W^\top x_i+s_b\in\operatorname{span}\{\one_K\}$ for every $i$;
\item $(S_W,s_b)=(v\one_K^\top+R_W,\ c\one_K+r_b)$ with $v\in\R^d$, $c\in\R$, $R_W\one_K=0$,
$r_b^\top\one_K=0$ and
\[
 R_W^\top x_i+r_b=0\qquad\text{for every } i .
\]
\end{enumerate}
\end{corollary}
\begin{proof}
With $\tx_i=(x_i;1)$ and $S=(S_W;s_b^\top)$ we have $S^\top\tx_i=S_W^\top x_i+s_b$, so (iii) is $S\in\mathcal Z$.
(i)$\Leftrightarrow$(ii)$\Leftrightarrow$(iii) is Theorem~\ref{thm:null}, because the Hessian with respect to
$(W,b)$ is the Hessian with respect to $\tW$ written in the same coordinates. For (iv), Lemma~\ref{lem:Z}
gives $S=\tilde v\one_K^\top+R$ with $\tilde v=(v;c)$, $R\one_K=0$ and $R^\top\tx_i=0$. Writing
$R=(R_W;r_b^\top)$, the condition $R\one_K=0$ is $R_W\one_K=0$ and $r_b^\top\one_K=0$, and
$R^\top\tx_i=R_W^\top x_i+r_b$.
\end{proof}

The four kinds of null directions are, explicitly:
\begin{enumerate}[label=(\roman*)]
\item \emph{Feature shifts} $(v\one_K^\top,0)$: add the same vector $v$ to every class weight. By
\eqref{eq:score-bias} the scores of sample $i$ move by $(v^\top x_i)\one_K$.
\item \emph{Bias shift} $(0,c\one_K)$: add the same constant $c$ to every class bias. Every score of
every sample moves by $c$. This direction exists for all data, whether or not the features span.
\item \emph{Data-null directions without bias} $(R_W,0)$, with $R_W^\top x_i=0$ for all $i$ and\\ $R_W\one_K=0$:
every column of $R_W$ is orthogonal to all features. On MNIST these are the rows of always-zero
pixels.
\item \emph{Mixed data-null directions} $(R_W,r_b)$ with $r_b\ne0$: they exist exactly when the
features satisfy an affine relation $u^\top x_i=\kappa\ne0$ for all $i$, for example a pixel that has
the same nonzero value in every image. Then $(u\,a^\top,\ -\kappa\,a)$ with $a\perp\one_K$ is a null
direction: the change of the feature scores is cancelled by the change of the bias.
\end{enumerate}
Directions (i)--(ii) form $\cN=\{\tilde v\otimes\one_K\}$ with $\tilde v=(v;c)\in\R^{\tilde d}$; directions (iii)--(iv)
form $\widetilde{\mathcal U}^\perp\otimes\one_K^\perp$, where $\widetilde{\mathcal U}=\operatorname{span}\{\tx_i\}$. Thus
\[
 \operatorname{null}H_0=\cN\ \text{exactly when no affine relation } u^\top x_i+c=0\ (\text{for all } i,\ (u,c)\ne0)\ \text{holds}.
\]

\begin{example}
Take $d=2$ features and a bias ($\tilde d=3$), $K=3$ classes, and data $x_1=(1,0)^\top$, $x_2=(2,0)^\top$: the second feature is
always zero. The augmented vectors $(1,0,1)^\top$ and $(2,0,1)^\top$ span a plane, so $r=2$, and
Lemma~\ref{lem:Z} gives $\dim\operatorname{null}H_0=3+(3-2)(3-1)=5$. A basis is
\[
 \underbrace{e_1\one_3^\top,\quad e_2\one_3^\top,\quad e_3\one_3^\top}_{\text{shifts of row 1, row 2 and the bias}},\qquad
 \underbrace{e_2a^\top,\ a\in\{(1,-1,0),(0,1,-1)\}}_{\text{always-zero feature}} ,
\]
where $e_3$ is the bias row. If instead the second feature were equal to $1$ in both samples,
$x_1=(1,1)^\top$, $x_2=(2,1)^\top$, then $u=(0,1)$, $\kappa=1$ is an affine relation, and $(e_2a^\top,\,-a)$
with $a\perp\one_3$ is a mixed null direction: raising feature 2's weights by $a$ and lowering the
bias by $a$ leaves all scores unchanged.
\end{example}

\begin{remark}[Spanning and data-null directions]\label{rem:span}
The augmented features span $\R^{\tilde d}$ exactly when the original features $x_i\in\R^d$
satisfy no nontrivial affine relation $a^\top x_i+c=0$ for all $i$. For MNIST, some border
pixels are zero in every image, so the augmented features do not span. Then
\[
 \mathcal U^\perp=\operatorname{span}\{e_j:\ \text{pixel }j\ \text{always zero}\},
\]
and by Lemma~\ref{lem:Z} and Theorem~\ref{thm:null}
\[
 \ker H_0=\cN\oplus\{e_j\otimes a:\ \text{pixel } j \text{ always zero},\ a\perp\one_K\}.
\]
The ridge term sets these rows to zero, and they are treated exactly by the per-feature
constructions below.
\end{remark}

\begin{remark}[The ridge objective]\label{rem:ridge-null}
$F_\lambda$ is not constant along $\mathcal Z$: for $S\in\mathcal Z$,
$F_\lambda(W+tS)=F_0(W)+\frac\lambda2\|W+tS\|_F^2$, and $H_\lambda[S]=\lambda S$. Thus $\mathcal Z$ is the eigenspace
of $H_\lambda$ for its smallest eigenvalue $\lambda$, a near-null space, and the ridge term selects
among the minimizers of $F_0$ modulo $\mathcal Z$ the one orthogonal to $\mathcal Z$.
\end{remark}

\section{Centering in CG}

\begin{theorem}\label{thm:cg}
Suppose $\lambda>0$. Initialize ridge-regularized Newton--CG at a centered weight matrix $W_0$ and
use a centered initial guess for each inner CG solve. In exact arithmetic, all inner CG iterates,
residuals and search directions, and all outer Newton iterates, are centered.
\end{theorem}
\begin{proof}
Fix an outer iterate $W$ with $W\one_K=0$. Its Newton equation is $As=b_N$ with
$A=H_\lambda(W)$ and $b_N=-\vecf(G_0+\lambda W)$.

\emph{The right-hand side is centered.} The class probabilities and the one-hot labels each sum to
one, so $G_0\one_K=\sum_ix_i(p_i-y_i)^\top\one_K=0$ by \eqref{eq:gradhess}; this includes the bias row.
Hence $(G_0+\lambda W)\one_K=\lambda W\one_K=0$, so $b_N\in\cC$.

\emph{The Hessian preserves centering.} By Theorem~\ref{thm:null}, $H_0$ is positive semidefinite, so
$A=H_0+\lambda I$ is positive definite. For $n\in\cN$, $An=\lambda n$. For $c\in\cC$, symmetry of $A$
gives $n^\top Ac=(An)^\top c=\lambda n^\top c=0$. Hence $Ac\in\cC$.

\emph{Inner CG induction.} Start with $s_0\in\cC$. Then $r_0=b_N-As_0\in\cC$ and $q_0=r_0\in\cC$. The
CG updates~\cite{Shewchuk}
\begin{equation}\label{eq:cg}
 s_{j+1}=s_j+\alpha_jq_j,\qquad r_{j+1}=r_j-\alpha_jAq_j,\qquad q_{j+1}=r_{j+1}+\beta_jq_j
\end{equation}
combine centered vectors with scalar coefficients, and $Aq_j\in\cC$. By induction all inner
iterates, residuals and directions are centered.

\emph{Outer Newton induction.} If $w_t=\vecf(W_t)\in\cC$, the approximate step $s^{(t)}$ returned by
CG is centered, so $w_{t+1}=w_t+\eta_ts^{(t)}\in\cC$ for any step length $\eta_t$.
\end{proof}

\begin{remark}[Unregularized bias]\label{rem:unreg-bias}
If the ridge term omits the bias row, then $A=H_0+\lambda E$, where $E$ is the identity except for a zero bias block. Then $A$ annihilates
the bias shift $e_{\tilde d}\otimes\one_K$ instead of scaling it by $\lambda$, and $A$ is singular. The proof of
Theorem~\ref{thm:cg} still shows $A\cC\subseteq\cC$ and $G_0\one_K=0$, and $A$ is positive definite on $\cC$
when the $x_i$ span $\R^{\tilde d}$. Hence CG started in $\cC$ remains in $\cC$ and solves the singular system
there. The statements below hold with the same change.
\end{remark}

\section{Centering in PCG}
Consider $As=b_N$ with $A$ and $M$ symmetric positive definite. The preconditioner $M$ is fixed
within each PCG solve, which applies $M^{-1}$ to the residuals. Let
\[
 Q=I_K-\frac1K\one_K\one_K^\top,\qquad P=I_{\tilde d}\otimes Q ,
\]
the orthogonal projectors onto $\one_K^\perp$ and $\cC$, respectively. $Q$ subtracts the class mean,
and $P$ does so in every row, including the bias row.

\begin{lemma}\label{lem:comm}
For any square matrix $M$ of the same size as $P$, $M\cC\subseteq\cC$ if and only if $PMP=MP$. If $M$
is symmetric, this condition is equivalent to $PM=MP$.
\end{lemma}
\begin{proof}
$P^2=P=P^\top$, $Px\in\cC$ for every $x$, and $Py=y$ exactly when $y\in\cC$. If $M\cC\subseteq\cC$, then
$MPx\in\cC$, so $PMPx=MPx$ for all $x$. Conversely, if $PMP=MP$ and $z\in\cC$, then
$PMz=PMPz=MPz=Mz$, so $Mz\in\cC$. If $M$ is symmetric and $PMP=MP$, transposing gives
$PMP=PM$, so $PM=MP$. Conversely, $PM=MP$ gives $PMP=MP^2=MP$.
\end{proof}

\begin{theorem}\label{thm:pcg}
Suppose $A\cC\subseteq\cC$. In exact arithmetic, the PCG iterates, residuals, preconditioned residuals
and search directions are centered for every $b_N,s_0\in\cC$ if and only if $PM=MP$.
\end{theorem}
\begin{proof}
Since $M$ is SPD, $M^{-1}$ exists and is symmetric, and $PM=MP\iff M^{-1}P=PM^{-1}$. By
Lemma~\ref{lem:comm}, this is equivalent to $M^{-1}\cC\subseteq\cC$.

($\Leftarrow$) Take centered $b_N$ and $s_0$. Then $r_0=b_N-As_0$, $z_0=M^{-1}r_0$ and $q_0=z_0$ are
centered. PCG uses the first two updates in \eqref{eq:cg}, $z_{j+1}=M^{-1}r_{j+1}$ and
$q_{j+1}=z_{j+1}+\beta_jq_j$. Since $A$ and $M^{-1}$ map $\cC$ into $\cC$, induction keeps all four
sequences centered.

($\Rightarrow$) Choose any $c\in\cC$, $b_N=c$ and $s_0=0$. Then $r_0=c$ and $z_0=M^{-1}c$ must be
centered. Thus $M^{-1}\cC\subseteq\cC$, which is equivalent to $PM=MP$.
\end{proof}

For $A=H_\lambda$, the outer update in Theorem~\ref{thm:cg} therefore preserves centering when each Newton
solve uses a centered initial guess and a preconditioner that maps $\cC$ into itself. For a
block-diagonal $M=\mathrm{blkdiag}(M_1,\dots,M_{\tilde d})$ with symmetric $K\times K$ blocks, $PM=MP$ holds exactly
when each block satisfies $M_j\one_K\in\operatorname{span}\{\one_K\}$.

\section{Preconditioner constructions}\label{sec:precond}
For a fixed Newton system, let
\begin{equation}\label{eq:Bj}
 B_j=\sum_{i=1}^Nx_{ij}^2C_i+\lambda I_K,\qquad j=1,\dots,\tilde d,
\end{equation}
where $x_{ij}$ is feature $j$ of sample $i$. These are the diagonal feature blocks of $H_\lambda$
under the ordering of Section~\ref{sec:model}. Because the bias feature is $x_{i,\tilde d}=1$, the bias block is
\[
 B_{\tilde d}=\sum_{i=1}^NC_i+\lambda I_K .
\]
Since $C_i\one_K=0$, every block satisfies $B_j\one_K=\lambda\one_K$.

\paragraph{Jacobi.} Set $D_j=\mathrm{diag}((B_j)_{11},\dots,(B_j)_{KK})$ and $M_J=\mathrm{blkdiag}(D_1,\dots,D_{\tilde d})$.
By symmetry, $D_j$ preserves $\one_K^\perp$ exactly when $D_j\one_K$ is a multiple of $\one_K$. The
entries of $D_j\one_K$ are the diagonal entries of $D_j$, so ordinary Jacobi preserves centering
exactly when the diagonal is constant across classes within each feature.

\paragraph{Class-averaged diagonal.} Define $m_j=K^{-1}\operatorname{tr}(B_j)$ and
\[
 M_{\mathrm{avg}}=\mathrm{blkdiag}(m_1I_K,\dots,m_{\tilde d}I_K).
\] Each block preserves centering and is positive definite
because $m_j\ge\lambda$.

\paragraph{Feature block.} Set $M_{\mathrm{FB}}=\mathrm{blkdiag}(B_1,\dots,B_{\tilde d})$. Each block is positive
definite and satisfies $B_j\one_K=\lambda\one_K$, so it preserves $\one_K^\perp$. This construction
retains cross-class curvature within each feature, including the bias.

\paragraph{Subsampled feature block.} Replace the data sum in \eqref{eq:Bj} by
$\sum_{i\in S}a_ix_{ij}^2C_i$ for a subset $S$ and nonnegative weights $a_i$. The resulting blocks
remain positive definite and send $\one_K$ to $\lambda\one_K$, so they preserve centering for any such
choice. The preconditioner may be rebuilt between Newton solves; Theorem~\ref{thm:pcg} assumes it stays
fixed within each solve.

\begin{figure}[ht]
\centering
\fbox{\begin{minipage}{0.95\linewidth}\small
\textbf{Shared Newton system.} Four samples, two features (no bias), three classes and $\lambda=1$.
Take zero feature weights and fixed class-logit offsets $\log p_k$, so every sample has
$p_i=p=(1/2,1/4,1/4)^\top$ and class covariance $C$:
\[
 X=\begin{pmatrix}1&1\\1&2\\2&0\\0&2\end{pmatrix},\quad X^\top X=\begin{pmatrix}6&3\\3&9\end{pmatrix},\quad
 C=\frac1{16}\begin{pmatrix}4&-2&-2\\-2&3&-1\\-2&-1&3\end{pmatrix},
\]
\[
 A=\begin{pmatrix}6C+I_3&3C\\3C&9C+I_3\end{pmatrix}.
\]
For all four solves $Mz=r$, use $r=(1,-1,0,0,0,0)^\top$ and report the first feature block $z_1$;
the second block of $z$ is zero in every case.
\begin{center}
\begin{tabular}{llll}
\toprule
Preconditioner & first block & $z_1$ & class sum\\
\midrule
(a) ordinary Jacobi & $\frac1{16}\mathrm{diag}(40,34,34)$ & $(2/5,\,-8/17,\,0)^\top$ & $-6/85$\\
(b) class-averaged & $\frac{36}{16}I_3$ & $(4/9,\,-4/9,\,0)^\top$ & $0$\\
(c) feature block & $6C+I_3$ & $\frac1{65}(20,-23,3)^\top$ & $0$\\
(d) subsampled$^*$ & $10C+I_3$ & $\frac1{133}(28,-33,5)^\top$ & $0$\\
\bottomrule
\end{tabular}
\end{center}
$^*$Rows 1 and 3 of $X$, each with weight 2.
\end{minipage}}
\caption{Four Jacobi-type preconditioners for the same regularized Hessian. In (d) the sampled
blocks are $10C+I_3$ and $2C+I_3$, while the Newton system uses all four samples. For this
centered residual, only ordinary Jacobi gives a nonzero class sum.}
\label{fig:example}
\end{figure}

\section{Feature blocks and the null space}\label{sec:fb-null}
The feature-block preconditioner is block Jacobi for the decomposition of $W$ into its rows,
$V_j=\{e_ja^\top:\ a\in\R^K\}$ for $j=1,\dots,\tilde d$. The first $d$ rows correspond to
the original features and row $\tilde d$ to the bias. The next result shows that the
preconditioner treats the common-shift directions exactly as the Hessian does.

\begin{proposition}\label{prop:fb-null}
For every iterate and every $\lambda>0$:
\begin{enumerate}[label=(\alph*)]
\item every common shift splits into the rows: $v\one_K^\top=\sum_jv_j\,e_j\one_K^\top$ with
$e_j\one_K^\top\in V_j$, and $F_0$ is constant along each piece;
\item $M_{\mathrm{FB}}n=\lambda n=H_\lambda n$ for every $n\in\cN$, so $M_{\mathrm{FB}}^{-1}H_\lambda$ is the identity on $\cN$;
\item ordinary Jacobi and the class-averaged diagonal do not have property (b): the first does not map
$\cN$ into itself unless each diagonal block is constant across classes, and the second maps $e_j\one_K^\top$
to $m_je_j\one_K^\top$ with $m_j=K^{-1}\operatorname{tr}(B_j)>\lambda$.
\end{enumerate}
\end{proposition}
\begin{proof}
(a) Each piece $v_je_j\one_K^\top$ has a constant row, so it shifts every score of sample $i$ by
$v_jx_{ij}$; by Theorem~\ref{thm:null} it is a constancy direction of $F_0$.
(b) By Theorem~\ref{thm:null}, $H_0n=0$, so $H_\lambda n=\lambda n$. The preconditioner acts row by row with
$B_j=\sum_ix_{ij}^2C_i+\lambda I_K$, and $B_j\one_K=\lambda\one_K$ because $C_i\one_K=0$.
(c) follows from the formulas in Section~\ref{sec:precond}.
\end{proof}

\begin{remark}
Property (b) means that the feature-block preconditioner reproduces the Hessian on the directions
that become singular as $\lambda\to0$; the preconditioned operator equals the identity there. In the
language of subspace correction, the row spaces $V_j$ decompose the kernel, the condition under which
such methods are robust for nearly singular problems~\cite{LWXZ,LP}. A quantitative analysis, including
the role of the data-null directions of Remark~\ref{rem:span}, is given in~\cite{AL-FM}. The class-averaged
diagonal preserves centering but scales $\cN$ by $m_j$ instead of $\lambda$; this is consistent with its
slower performance in Section~\ref{sec:experiments}.
\end{remark}

\section{Preliminary MNIST experiments}\label{sec:experiments}
The MATLAB benchmark compared unpreconditioned Newton--CG with the four preconditioned variants on
six MNIST training-set sizes. The benchmark uses all $d=784$ pixel coordinates of each
$28\times28$ image and omits the intercept. A bias-augmented MNIST model would have
$\tilde d=785$ rows of weights. Tables~\ref{tab:total} and~\ref{tab:inner}
present the recorded times, rounded to four decimal places. Table~\ref{tab:steps} gives the outer step
counts and accuracies. In the benchmark, the number of inner solves equals the number of Newton
steps, and the gradient evaluation count is one larger in every run.

\subsection{Stopping criteria and preconditioner setup}\label{sec:mnist-setup}
The MATLAB code minimizes $F_0(W)/N+(\lambda/2)\|W\|_F^2$ with $\lambda=10^{-5}$, starting at $W_0=0$.
Let $g_t$ and $A_t$ denote the gradient vector and Hessian of this objective at $W_t$. The outer
Newton loop and the inner CG or PCG solve use
\[
 \|g_t\|_2\le10^{-10}\|g_0\|_2,\qquad \|A_ts+g_t\|_2^2\le10^{-2}\|g_t\|_2^2 .
\]
CG or PCG starts at $s=0$ and recomputes the residual to verify the $0.1$ relative tolerance. The
limits are 3,000 accepted Newton updates and 5,000 inner iterations per solve. Training also stops
if Armijo backtracking fails after 25 halvings.

Each preconditioner is rebuilt between solves. With $C_i$ from \eqref{eq:gradhess}, the feature-$j$
block is $B_j(S)=\lambda I_K+|S|^{-1}\sum_{i\in S}x_{ij}^2C_i$. The full blocks use all $N$ examples. Their
diagonals and mean diagonals give ordinary and class-averaged Jacobi, respectively. The subsampled
method draws $\min(N,2000)$ examples uniformly without replacement (seed $2026+N$) and keeps those
indices fixed. Both block methods invert the centered $9\times9$ blocks by Cholesky and scale the
common-shift component by $1/\lambda$. The gradient and Hessian--vector products use all $N$ examples.

\begin{table}[ht]
\centering
\caption{Total wall-clock time in seconds. Bold denotes the lowest time in each row.}
\label{tab:total}
\begin{tabular}{rrrrrr}
\toprule
$N$ & CG & Jacobi & Class average & Feature block & Subsampled\\
\midrule
100 & \textbf{0.0568} & 0.0748 & 0.0642 & 0.1570 & 0.1334\\
300 & \textbf{0.0947} & 0.1151 & 0.1152 & 0.2078 & 0.1913\\
1,000 & \textbf{0.2639} & 0.4454 & 0.4069 & 0.5642 & 0.5611\\
10,000 & \textbf{3.9475} & 6.0911 & 6.3940 & 5.5875 & 5.8014\\
30,000 & 22.7840 & 30.3127 & 25.2234 & \textbf{15.5937} & 20.8362\\
60,000 & 47.8795 & 76.9620 & 52.1914 & 36.2601 & \textbf{33.9065}\\
\bottomrule
\end{tabular}
\end{table}

\begin{table}[ht]
\centering
\caption{Cumulative time in the inner CG or PCG solves, in seconds. Bold denotes the lowest time in each row.}
\label{tab:inner}
\begin{tabular}{rrrrrr}
\toprule
$N$ & CG & Jacobi & Class average & Feature block & Subsampled\\
\midrule
100 & \textbf{0.0371} & 0.0505 & 0.0517 & 0.0755 & 0.0676\\
300 & \textbf{0.0703} & 0.0959 & 0.0970 & 0.1249 & 0.1126\\
1,000 & \textbf{0.2264} & 0.3887 & 0.3575 & 0.4287 & 0.4205\\
10,000 & \textbf{3.7875} & 5.8190 & 6.0618 & 4.7899 & 5.3619\\
30,000 & 22.1970 & 29.2381 & 23.7354 & \textbf{13.5701} & 19.9461\\
60,000 & 46.6022 & 74.2667 & 49.3546 & \textbf{31.9071} & 32.2248\\
\bottomrule
\end{tabular}
\end{table}

\begin{table}[ht]
\centering
\caption{Outer Newton steps and classification accuracy. Each accuracy applies to all five solvers at that sample size.}
\label{tab:steps}
\setlength{\tabcolsep}{4pt}\small
\begin{tabular}{rrrrrr|rrr}
\toprule
 & \multicolumn{5}{c|}{Outer Newton steps} & \multicolumn{3}{c}{Accuracy (\%)}\\
$N$ & CG & Jacobi & Avg. & Block & Subs. & Fitted & Train & Test\\
\midrule
100 & 11 & 12 & 12 & 13 & 13 & 100.00 & 68.11 & 67.93\\
300 & 13 & 15 & 14 & 14 & 14 & 100.00 & 78.68 & 79.23\\
1,000 & 17 & 20 & 17 & 17 & 17 & 100.00 & 85.11 & 85.31\\
10,000 & 15 & 18 & 20 & 20 & 23 & 99.53 & 89.95 & 88.88\\
30,000 & 14 & 14 & 19 & 16 & 16 & 95.11 & 93.12 & 91.94\\
60,000 & 14 & 16 & 17 & 17 & 16 & 94.03 & 94.03 & 92.65\\
\bottomrule
\end{tabular}
\end{table}

Unpreconditioned CG gave the lowest total and inner-solve times through $N=10{,}000$. At
$N=30{,}000$, feature-block PCG reduced total time from 22.7840 to 15.5937 seconds, a 31.6\%
reduction, and cumulative inner-solve time by 38.9\%. At $N=60{,}000$, feature-block PCG reduced the
same metrics by 24.3\% and 31.5\%, respectively. The subsampled variant had the lowest total time at
$N=60{,}000$, a 29.2\% reduction relative to CG. At this size the full feature-block method spent
slightly less time in the inner solves than the subsampled method, while the subsampled method had
lower end-to-end time. Both block methods took more outer steps than the baseline at the two
largest sizes.

The class-averaged diagonal and ordinary Jacobi variants had higher total times than CG at all six
sizes. The class-averaged diagonal result in particular shows that enforcing centering alone is
insufficient to improve runtime on this benchmark, in agreement with Proposition~\ref{prop:fb-null}(c):
the gain comes from retaining the class covariance. All five methods reached the same test accuracy
at the precision reported.

\subsection{Newton--PCG in the full space without centering}\label{sec:fullspace}
The MNIST runs started at $W_0=0$ and omitted the intercept. By Theorem~\ref{thm:cg}, plain CG
preserves centering in this setting. To test the method with the bias and
without centering, we repeated the protocol of the previous subsection in the full parameterization
$(W,b)$, with no projection, from an uncentered start. The data are the $8\times8$ handwritten
digits~\cite{UCIdigits} distributed with scikit-learn~\cite{sklearn} ($1{,}797$ images, $K=10$), scaled to
$[0,1]$. For each training set, $d$ is the number of pixel coordinates retained after
removing always-zero pixels from the original $64$. The constant bias feature gives
$\tilde d=d+1$ columns in the design matrix. The solver is the Newton--CG method of the previous
subsection with the same tolerances, limits and Armijo rule; the blocks $B_j$, including the bias
block, are formed from all samples and inverted directly, without centering. The uncentered start
has independent standard normal entries. The runs were made in Python; the random training subsets
and $W_0$ are drawn with seed~$0$. Each entry of Tables~\ref{tab:full-N} and~\ref{tab:full-lam} gives the
number of outer Newton steps and the total number of inner CG iterations.

\begin{table}[ht]
\centering
\caption{Full space with bias, uncentered start, $\lambda=10^{-5}$: outer Newton steps / total inner CG
iterations. The last column gives the rank of the augmented data matrix and its
number of columns $\tilde d$.}
\label{tab:full-N}
\setlength{\tabcolsep}{5pt}
\begin{tabular}{rrrrrc}
\toprule
$N$ & CG & Jacobi & Class average & Feature block & rank / columns\\
\midrule
40 & 22/697 & 21/578 & 22/622 & \textbf{18/396} & 40/54\\
100 & 20/687 & 28/882 & 23/914 & \textbf{21/567} & 57/57\\
300 & 20/467 & 18/459 & 18/519 & \textbf{18/433} & 58/58\\
1,797 & 17/473 & 19/644 & 21/686 & \textbf{19/456} & 62/62\\
\bottomrule
\end{tabular}
\end{table}

\begin{table}[ht]
\centering
\caption{Full space with bias, $N=1{,}797$: outer Newton steps / total inner CG iterations, from an
uncentered start and from $W_0=0$.}
\label{tab:full-lam}
\setlength{\tabcolsep}{5pt}
\begin{tabular}{rlrrrr}
\toprule
$\lambda$ & start & CG & Jacobi & Class average & Feature block\\
\midrule
$10^{-3}$ & uncentered & \textbf{14/188} & 15/217 & 16/253 & 14/206\\
          & $W_0=0$    & \textbf{12/164} & 11/192 & 11/185 & 11/186\\
$10^{-5}$ & uncentered & \textbf{19/463} & 20/663 & 20/624 & 18/520\\
          & $W_0=0$    & \textbf{14/383} & 14/608 & 14/545 & 14/483\\
$10^{-7}$ & uncentered & \textbf{19/595} & 24/1,051 & 26/1,063 & 34/980\\
          & $W_0=0$    & \textbf{17/658} & 17/1,078 & 17/924 & 17/805\\
\bottomrule
\end{tabular}
\end{table}

\begin{table}[ht]
\centering
\caption{Full space with bias, $N=1{,}797$, uncentered start: total inner CG iterations for five
random starts (seeds $0$--$4$).}
\label{tab:full-seeds}
\begin{tabular}{rlc}
\toprule
$\lambda$ & method & inner CG iterations (mean)\\
\midrule
$10^{-5}$ & CG & 550, 447, 534, 520, 597\quad(530)\\
          & feature block & 550, 533, 521, 577, 580\quad(552)\\
$10^{-7}$ & CG & 950, 661, 890, 806, 1,732\quad(1,008)\\
          & feature block & 955, 1,021, 849, 780, 1,050\quad(931)\\
\bottomrule
\end{tabular}
\end{table}

All methods converge in the full space with the bias and without any projection. From $W_0=0$,
unpreconditioned CG needs the fewest inner iterations, as on MNIST for $N\le10{,}000$, and ordinary
Jacobi and the class-averaged diagonal are slower than the feature block at small $\lambda$. From
an uncentered start, the feature block needs the fewest inner iterations at every training-set size
in Table~\ref{tab:full-N}, including the rank-deficient case $N=40$. Across random starts
(Table~\ref{tab:full-seeds}), the two methods have similar mean cost, but the cost of CG varies more:
at $\lambda=10^{-7}$ its counts range from $661$ to $1{,}732$, while the feature block stays between
$780$ and $1{,}050$. This is consistent with Proposition~\ref{prop:fb-null}(b). The common shifts are
eigenvectors of $H_\lambda$ with the small eigenvalue $\lambda$ (Remark~\ref{rem:ridge-null}), but
$M_{\mathrm{FB}}^{-1}H_\lambda$ is the identity on them. Their effect on plain CG is limited here because the
component of the Newton right-hand side along $\cN$ is $\lambda W\one_K$, which is small, and the relative
inner tolerance is $0.1$. These are small runs on a proxy data set; repeating them on MNIST with the
bias, from an uncentered start and at smaller $\lambda$, is planned.

\subsection{MNIST experiments at smaller ridge parameters}\label{sec:mnist-smaller-ridge}
Tables~\ref{tab:mnist-lambda-8} and~\ref{tab:mnist-lambda-10} report follow-up runs at $\lambda=10^{-8}$ and $10^{-10}$, respectively.
We compare the five solvers of Section~\ref{sec:mnist-setup} by wall-clock time and
cumulative inner iterations within each ridge value. We use the reported inner-solve
failures to assess whether outer convergence was accompanied by successful inner solves.

\begin{table}[ht]
\centering
\caption{MNIST results at $\lambda=10^{-8}$. Bold marks the minimum within each row.}
\label{tab:mnist-lambda-8}
\small
\setlength{\tabcolsep}{3pt}
\begin{tabular*}{\linewidth}{@{\extracolsep{\fill}}rrrrrr@{}}
\toprule
\multicolumn{6}{c}{Total wall-clock time (s)} \\[1pt]
$N$ & CG & Jacobi & Class avg. & Feature block & Subsampled \\ \midrule
100 & 0.0643 & 0.0687 & \textbf{0.0504} & 0.1394 & 0.1229 \\
300 & \textbf{0.0704} & 0.0907 & 0.0946 & 0.1788 & 0.1615 \\
1,000 & \textbf{0.2371} & 0.4403 & 0.4217 & 0.5995 & 0.6576 \\
10,000 & \textbf{7.8812} & 21.0817 & 22.0593 & 18.8477 & 45.8449 \\
30,000 & 724.2842 & 673.8022 & 318.1598 & \textbf{55.1598} & 718.9450 \\
60,000 & 1,408.0058 & 1,003.7672 & 663.7414 & \textbf{73.4609} & 678.3282 \\
\midrule
\multicolumn{6}{c}{Total inner CG or PCG iterations} \\[1pt]
$N$ & CG & Jacobi & Class avg. & Feature block & Subsampled \\ \midrule
100 & \textbf{190} & 216 & 221 & 242 & 242 \\
300 & \textbf{240} & 362 & 356 & 338 & 338 \\
1,000 & \textbf{490} & 921 & 956 & 906 & 906 \\
10,000 & \textbf{2,914} & 7,695 & 7,575 & 6,012 & 16,014 \\
30,000 & 51,733 & 47,557 & 22,298 & \textbf{3,669} & 51,870 \\
60,000 & 47,263 & 33,888 & 22,478 & \textbf{2,212} & 22,781 \\
\bottomrule
\end{tabular*}
\end{table}

At $\lambda=10^{-8}$, plain CG was fastest at $N=300$, 1,000 and 10,000,
and the class-averaged diagonal was fastest at $N=100$. The full feature block was
fastest at $N=30{,}000$ and 60,000, with speedups of $13.1\times$ and $19.2\times$
over CG, respectively. At $N=60{,}000$, CG recorded two inner-solve failures
and the full feature block recorded none.

\begin{table}[ht]
\centering
\caption{MNIST results at $\lambda=10^{-10}$. Bold marks the minimum within each row. The 60,000-example run timed out.}
\label{tab:mnist-lambda-10}
\small
\setlength{\tabcolsep}{3pt}
\begin{tabular*}{\linewidth}{@{\extracolsep{\fill}}rrrrrr@{}}
\toprule
\multicolumn{6}{c}{Total wall-clock time (s)} \\[1pt]
$N$ & CG & Jacobi & Class avg. & Feature block & Subsampled \\ \midrule
100 & 0.0895 & 0.0844 & \textbf{0.0647} & 0.1682 & 0.1522 \\
300 & \textbf{0.0982} & 0.1151 & 0.1414 & 0.2573 & 0.2330 \\
1,000 & \textbf{0.3596} & 0.5149 & 0.6189 & 0.8026 & 0.8210 \\
10,000 & \textbf{13.8077} & 66.2003 & 81.5184 & 68.8067 & 591.6473 \\
30,000 & 9,483.4521 & 7,166.3963 & 3,822.7633 & \textbf{225.8257} & 10,556.2175 \\
60,000 & --- & --- & --- & --- & --- \\
\midrule
\multicolumn{6}{c}{Total inner CG or PCG iterations} \\[1pt]
$N$ & CG & Jacobi & Class avg. & Feature block & Subsampled \\ \midrule
100 & \textbf{174} & 230 & 234 & 226 & 226 \\
300 & \textbf{232} & 311 & 384 & 344 & 344 \\
1,000 & \textbf{555} & 780 & 991 & 903 & 903 \\
10,000 & \textbf{4,043} & 18,680 & 22,994 & 17,250 & 159,723 \\
30,000 & 640,762 & 541,572 & 299,661 & \textbf{17,660} & 647,079 \\
60,000 & --- & --- & --- & --- & --- \\
\bottomrule
\end{tabular*}
\end{table}

At $\lambda=10^{-10}$ and $N=30{,}000$, the full feature block took 225.83 s
versus 9,483.45 s for CG ($42.0\times$ speedup). The full feature block also used
the fewest inner iterations (17,660) and recorded zero inner-solve failures.
CG, Jacobi, the class-averaged diagonal and the subsampled block recorded
114, 90, 49 and 99 failures, respectively. All five runs reported outer convergence.

At $N=30{,}000$, peak preconditioned-residual symmetry leakage was 0.635 and
0.705 for ordinary Jacobi at $10^{-8}$ and $10^{-10}$, versus $5.19\times10^{-10}$
and $4.30\times10^{-8}$ for the full feature block. Test accuracy at this size was
90.12\% and 89.72\%, respectively, for all five solvers. Across all recorded
$(N,\lambda)$ pairs, the within-pair spread was at most 0.04 percentage points.

\section{Conclusion}
Softmax common-shift symmetry for weights and biases
gives an invariant centered subspace for ridge-regularized Newton systems.
A symmetric positive definite preconditioner preserves centering in every
centered PCG solve exactly when it leaves the common-shift subspace
invariant. The feature-block methods satisfy this criterion and reproduce the
Hessian on the null space. Plain CG generally had lower cost at small sample
sizes. At $N=30{,}000$, the full feature block was fastest at all three tested
ridge values, with larger speedups over CG in the smaller-ridge runs.
Experiments with an intercept and centered features are a natural next step.

\paragraph{Author contributions and use of AI tools}
T.~Ahmed formulated the centering problem for Newton--CG in multiclass logistic regression,
proved the centering results for CG and PCG (Lemma~\ref{lem:C}, Theorem~\ref{thm:cg},
Lemma~\ref{lem:comm} and Theorem~\ref{thm:pcg}), constructed and analyzed the four preconditioners including the
worked example of Figure~1, and designed, implemented and ran the MATLAB experiments on MNIST in
Section~\ref{sec:experiments} and Appendix~A.
Y.-J.~Lee supervised the project and extended it in three directions: including the bias throughout
the analysis, characterizing the null space of the loss and proving that it coincides with the
null space of the Hessian at every point (Sections~\ref{sec:null} and~\ref{sec:null-bias}), and relating the feature-block
preconditioner to the kernel decomposition condition of subspace correction theory
(Section~\ref{sec:fb-null}).
An AI assistant (Claude, Anthropic) was used under the direction of Y.-J.~Lee to draft the proofs of
these extensions, to restructure and edit the manuscript, to check the worked example in exact
arithmetic, to implement and run the full-space Python tests of Section~\ref{sec:fullspace}, and to prepare the \LaTeX\ formatting and bibliography. All content was reviewed by the
authors, who take full responsibility for it.

\bibliographystyle{siam}
\bibliography{Ahmed_SIURO_refs}

@unpublished{AL-FM,
  author = {Ahmed, Tasneem and Lee, Young-Ju},
  title  = {Feature-mode subspace correction for weakly regularized multiclass logistic regression},
  note   = {In preparation}
}

@article{DES,
  author  = {Dembo, Ron S. and Eisenstat, Stanley C. and Steihaug, Trond},
  title   = {Inexact {N}ewton methods},
  journal = {SIAM Journal on Numerical Analysis}, volume = {19}, number = {2}, pages = {400--408}, year = {1982},
  doi     = {10.1137/0719025}
}

@inproceedings{HCL,
  author    = {Hsia, Chih-Yang and Chiang, Wei-Lin and Lin, Chih-Jen},
  title     = {Preconditioned conjugate gradient methods in truncated {N}ewton frameworks for large-scale linear classification},
  booktitle = {Proceedings of the 10th Asian Conference on Machine Learning},
  series    = {PMLR}, volume = {95}, pages = {312--326}, year = {2018}
}

@article{HS,
  author  = {Hestenes, Magnus R. and Stiefel, Eduard},
  title   = {Methods of conjugate gradients for solving linear systems},
  journal = {Journal of Research of the National Bureau of Standards}, volume = {49}, pages = {409--436}, year = {1952}
}

@article{KNR,
  author  = {Kan, Kelvin and Nagy, James G. and Ruthotto, Lars},
  title   = {{LSEMINK}: A modified {N}ewton--{K}rylov method for log-sum-exp minimization},
  journal = {Electronic Transactions on Numerical Analysis}, volume = {60}, pages = {618--635}, year = {2024},
  doi     = {10.1553/etna_vol60s618}
}

@article{LeCun,
  author  = {LeCun, Yann and Bottou, L{\'e}on and Bengio, Yoshua and Haffner, Patrick},
  title   = {Gradient-based learning applied to document recognition},
  journal = {Proceedings of the IEEE}, volume = {86}, number = {11}, pages = {2278--2324}, year = {1998},
  doi     = {10.1109/5.726791}
}

@article{LP,
  author  = {Lee, Young-Ju and Park, Jongho},
  title   = {Parallel subspace correction methods for semicoercive and nearly semicoercive convex optimization with applications to nonlinear {PDE}s},
  journal = {Mathematics of Computation}, year = {2025}, note = {Published electronically},
  doi     = {10.1090/mcom/4172}
}

@article{LWK,
  author  = {Lin, Chih-Jen and Weng, Ruby C. and Keerthi, S. Sathiya},
  title   = {Trust region {N}ewton method for large-scale logistic regression},
  journal = {Journal of Machine Learning Research}, volume = {9}, pages = {627--650}, year = {2008}
}

@article{LWXZ,
  author  = {Lee, Young-Ju and Wu, Jinbiao and Xu, Jinchao and Zikatanov, Ludmil},
  title   = {Robust subspace correction methods for nearly singular systems},
  journal = {Mathematical Models and Methods in Applied Sciences}, volume = {17}, number = {11}, pages = {1937--1963}, year = {2007}
}

@book{Rockafellar,
  author = {Rockafellar, R. Tyrrell}, title = {Convex Analysis},
  publisher = {Princeton University Press}, address = {Princeton, NJ}, year = {1970}
}

@techreport{Shewchuk,
  author      = {Shewchuk, Jonathan R.},
  title       = {An Introduction to the Conjugate Gradient Method Without the Agonizing Pain},
  institution = {School of Computer Science, Carnegie Mellon University},
  number      = {CMU-CS-94-125}, year = {1994}
}

@misc{UCIdigits,
  author       = {E. Alpaydin and C. Kaynak},
  title        = {Optical Recognition of Handwritten Digits},
  howpublished = {UCI Machine Learning Repository},
  year         = {1998},
  note         = {\url{https://doi.org/10.24432/C50P49}}
}

@article{sklearn,
  author  = {F. Pedregosa and G. Varoquaux and A. Gramfort and V. Michel and B. Thirion and O. Grisel and M. Blondel and P. Prettenhofer and R. Weiss and V. Dubourg and J. Vanderplas and A. Passos and D. Cournapeau and M. Brucher and M. Perrot and E. Duchesnay},
  title   = {Scikit-learn: Machine Learning in {P}ython},
  journal = {J. Mach. Learn. Res.},
  volume  = {12},
  pages   = {2825--2830},
  year    = {2011}
}

\appendix
\section{MNIST results with and without null-space correction}
These preliminary Newton--CG experiments compare training with null-space correction enabled and
disabled at six MNIST training-set sizes $N$, using $d=784$ pixel features and $\lambda=0.1$
in the full parameterization. They were reported in Tasneem Ahmed's null-space correction slides and are
separate from the benchmark above. By Theorem~\ref{thm:cg}, Newton--CG started at $W_0=0$ never leaves
$\cC$ in exact arithmetic, so the correction can only remove round-off; consistent with this,
enabling it increased training time at every size and changed test accuracy by at most 0.03
percentage points.

\begin{table}[ht]
\centering
\caption{Full parameterization. Off and on refer to null-space correction.}
\begin{tabular}{rrrrrrr}
\toprule
 & \multicolumn{2}{c}{Time (s)} & \multicolumn{2}{c}{Train acc.\ (\%)} & \multicolumn{2}{c}{Test acc.\ (\%)}\\
\cmidrule(lr){2-3}\cmidrule(lr){4-5}\cmidrule(lr){6-7}
$N$ & Off & On & Off & On & Off & On\\
\midrule
100 & 0.15 & 0.20 & 67.09 & 67.09 & 66.84 & 66.84\\
300 & 0.33 & 0.42 & 78.23 & 78.23 & 78.70 & 78.70\\
1,000 & 1.12 & 1.41 & 84.55 & 84.55 & 84.71 & 84.71\\
10,000 & 25.94 & 28.22 & 88.45 & 88.45 & 87.38 & 87.38\\
30,000 & 474.56 & 563.73 & 92.06 & 92.06 & 89.57 & 89.57\\
60,000 & 1,169.93 & 1,272.22 & 93.52 & 93.53 & 91.35 & 91.32\\
\bottomrule
\end{tabular}
\end{table}

\end{document}